\documentclass{amsart}
\usepackage{amsmath,amsthm,amssymb,IMjournal}

\usepackage[cmtip, all]{xy}
\usepackage{comment}
\usepackage{tikz-cd}
\usepackage{hyperref} 

\newtheorem{thm}{Theorem}[section]

\newtheorem{lem}[thm]{Lemma}

\theoremstyle{definition}

\newtheorem{defn}[thm]{Definition}
\newtheorem{remk}[thm]{Remark}
\newtheorem{remks}[thm]{Remarks}

\newtheorem{exm}[thm]{Example}
\newtheorem{exms}[thm]{Examples}
\newtheorem{notat}[thm]{Notation}
\numberwithin{equation}{section}
\numberwithin{equation}{section}

\newtheorem{obs}[thm]{Observation}

{\hfill$\square$\end{defn}}
{\hfill$\square$\end{remk}}
{\hfill$\square$\end{remks}}
{\hfill$\square$\end{exm}}
{\hfill$\square$\end{exms}}
{\hfill$\square$\end{notat}}

\newcommand{\cl}{{\rm cl}}

\newcommand{\Pic}{{\rm Pic}}

\newcommand{\Spec}{{\rm Spec}}

\newcommand{\gp}{{\rm gp}}

\newcommand{\ds}{{/\kern-3pt/}}

\newcommand{\tuborg}{\left\{\begin{array}{ll}}
\newcommand{\sluttuborg}{\end{array}\right.}

\newcommand{\BQ}{\mbox{$\mathbb Q$}}

	\newcommand{\BZ}{\mbox{$\mathbb Z$}}

\newcommand{\CI}{\mbox{$\mathcal I$}}

	\newcommand{\p}{\mbox{$\mathfrak p$}}

\newcommand {\Nil}{{\rm Nil }}

\newcommand {\U}{{\rm U}}

\newcommand {\Rad}{{\rm Rad}}

\newcommand {\QF}{{\rm QF}}
\newcommand {\PQF}{{\rm PQF}}

\newcounter{elno}

\newcounter{elno-abc}   

\newcounter{elno-abc-prime}

\begin{document}

\title{A study of invertible modules over certain extensions of monoid algebras}

\author{\|Md Abu |Raihan| \ORC{0009-0003-7406-0604}}



\abstract 
   For an extension $A \subset B$ of rings, the group of invertible $A$-submodules of $B$ is denoted by $\CI(A,B)$. Let $A \subset B$ be an extension of reduced rings and let $M$ be a commutative, cancellative, and torsion-free monoid (not necessarily positive), with $I$ a radical ideal in $M$. We consider the case when $A$ is not subintegrally closed in $B$ and under the assumption that $\mathbb{Q} \subset A$, we establish the following results:
$(1)$ $\CI(A[M], {}^+\!\!A[M]) \cong \mathbb{Z}[M] \otimes_{\mathbb{Z}} \CI(A, {}^+\!\!A).$
$(2)$ $\CI(A[M], {}^+\!\!A[M]) \cong \mathbb{Z}[M'] \otimes_{\mathbb{Z}} \CI(A[\U(M)], {}^+\!\!A[\U(M)]).$
$(3)$ $\CI\left(\frac{A[M]}{IA[M]}, \frac{{}^+\!\!A[M]}{I{}^+\!\!A[M]}\right) \cong \frac{\mathbb{Z}[M]}{I \mathbb{Z}[M]} \otimes_{\mathbb{Z}} \CI(A,{}^+\!\!A).$
$(4)$ $\CI\left(\frac{A[M]}{IA[M]}, \frac{{}^+\!\!A[M]}{I{}^+\!\!A[M]}\right) \cong \frac{\mathbb{Z}[M']}{I \mathbb{Z}[M']} \otimes_{\mathbb{Z}} \CI(A[\U(M)], {}^+\!\!A[\U(M)]),$
where $M' := (M \setminus \U(M)) \cup \{1\}$ is a positive submonoid of $M$ and ${}^+\!\!A$ is the subintegral closure of $A$ in $B$. 
\endabstract


\endsubjclass

\section{Introduction}
Given a ring extension $A \subset B$, the group $\mathcal{I}(A,B)$ is defined as the group of invertible $A$-submodules of $B$. This group was introduced by Roberts and Singh \cite{Roberts and Singh} as a relative analogue of the Picard group. One recovers $\Pic(A)$ from $\mathcal{I}(A,B)$ by taking $B$ to be the total quotient ring of the reduced ring $A$, as described in the exact sequence in (\ref{Roberts_Sq}). In the literature, $\mathcal{I}(A,B)$ is sometimes also denoted by $\Pic~{\Phi f}$ (see \cite{BassMurthy1967}, \cite{Traverso1970}).
\par
The connections between $\mathcal{I}(A,B)$ and subintegral extensions, as well as several aspects of subintegrality, have been extensively developed in a series of works by Reid, Roberts, and Singh \cite{Reid Roberts Singh}, \cite{RR00}, \cite{Singh1996}, \cite{Roberts and Singh}, \cite{Singh}, \cite{RR01}. Sadhu and Singh \cite[Theorem~2.6]{Sadhu and Singh} showed that $A$ is subintegrally closed in $B$ if and only if $\mathcal{I}(A, B) \cong \mathcal{I}(A[X], B[X])$. They also investigated the relationship between the groups $\CI(A, B)$ and $\CI(A[X], B[X])$ in the case when $A$ is not subintegrally closed in $B$. 
\par
We proceed by recalling known results regarding the relative $\mathrm{K}$-theory of extensions of monoid algebras.
Over the past few decades, the $\mathrm{K}$-theory of monoid algebras has evolved considerably, spearheaded by the influential works of Anderson \cite{An78, An88, An90} and Gubeladze \cite{Gu85, Gu87, Gu89, Gu95, Gu05, Gu18}. Beyond $\mathrm{K}$-theoretic developments, various structural and geometric aspects of monoid algebras have been examined from diverse angles in the literature (see \cite{Sa16, Sa21}, \cite{KeSa15}, \cite{KrSa17}, \cite{CHMWW2012}, \cite{CHMWW2018}, \cite{BhRaSa26}, and \cite{KM2022}). These algebras are also commonly termed \emph{semigroup rings}, particularly when viewed through the lens of algebraic geometry. For a thorough exposition of both the algebraic and geometric facets of monoid algebras, we refer the reader to the monographs \cite{CLS2011} and \cite{B-G}.
\par
Sarwar \cite[Theorem~1.4]{Sarwar} extended this result in a natural way to the setting of positive monoid algebras. 
More generally, Roberts, Raihan, and Sarwar \cite[Theorem~3.1]{RS25} provides necessary and sufficient conditions for the isomorphism $\CI(A, B) \cong \CI(A[M], B[N])$ to hold, where $M \subset N$ is an extension of commutative, cancellative, and torsion-free monoids (not necessarily positive) and $A \subset B$ is an extension of reduced rings. Utilizing this result, we obtain an analogue of \cite[Theorem~1.4]{Sarwar}, formulated explicitly in the following theorem.

\begin{thm}[cf. Theorem~\ref{Thm_1}] \label{Thm_1_Intro}
     Let $A\subset B$ be an extension of reduced rings and let $^+\!\!A$ denotes the subintegral closure of $A$ in $B$. Assume $M$ is a commutative cancellative torsion-free monoid (not necessarily positive).
    \begin{enumerate}
        \item 
      If the natural map $\CI(^+\!\!A,B) \rightarrow \CI(^+\!\!A[\U(M)],B[\U(M)])$ is an isomorphism, then the following diagram 
 {\small     
 \[
\begin{tikzcd}
1 \arrow[r] & \CI(A,^+\!\!A) \arrow[r, "i"] \arrow[d, "{\theta(A,^+\!\!A)}"'] & \CI(A,B) \arrow[r, "{\varphi(A,^+\!\!A,B)}"] \arrow[d, "{\theta(A,B)}"'] & \CI(^+\!\!A,B) \arrow[r] \arrow[d, "{       \theta(^+\!\!A,B)}" '] & 1 \\
1 \arrow[r] & \CI(A[M],^+\!\!A[M]) \arrow[r, " i'"]                                    & \CI(A[M],B[M]) \arrow[r, "\varphi' "]                                      & \CI(^+\!\!A[M],B[M]) \arrow[r]                               & 1
\end{tikzcd}
\]
}
is commutative with exact rows, where $\varphi' := \varphi(A[M],^+\!\!A[M],B[M])$.

     \item 
 If $\mathbb{Q}\subset A$, then $\CI(A[M],^+\!\!A[M])\cong \mathbb{Z}[M]\otimes_{\mathbb{Z}}\CI(A,^+\!\!A).$
 \end{enumerate}
\end{thm}

Roberts, Raihan, and Sarwar \cite[Theorem~3.3]{RS25} provide necessary and sufficient conditions for the isomorphism $\CI(A[M], B[N]) \cong \CI(A[\U(M)], B[\U(N)])$, where $M \subset N$ is an extension of commutative cancellative torsion-free monoids (not necessarily positive) and $A \subset B$ is an extension of rings. Building on this result, we establish an analogue of \cite[Theorem~1.4]{Sarwar}, which is stated precisely in the following theorem.

\begin{thm}[cf. Theorem~\ref{Thm_2}]\label{Thm_2_Intro}
     Let $A\subset B$ be an extension of rings and let $^+\!\!A$ denotes the subintegral closure of $A$ in $B$. Assume that $M$ is a commutative cancellative torsion-free monoid (not necessarily positive). Then\\
$(1)$ the following diagram 
 {\scriptsize
 \[
\begin{tikzcd}
1 \arrow[r] & \CI(A[\U(M)],^+\!\!A[\U(M)]) \arrow[r, "i"] \arrow[d, "{\theta_1}"'] & \CI(A[\U(M)],B[\U(M)]) \arrow[r, "{\varphi}"] \arrow[d, "{\theta_2}"'] & \CI(^+\!\!A[\U(M)],B[\U(M)]) \arrow[r] \arrow[d, "{       \theta_3}" '] & 1 \\
1 \arrow[r] & \CI(A[M],^+\!\!A[M]) \arrow[r, "i'"]                                    & \CI(A[M],B[M]) \arrow[r, "\varphi' "]                                      & \CI(^+\!\!A[M],B[M]) \arrow[r]                               & 1
\end{tikzcd}
\]
}
is commutative with exact rows, where $\varphi:= \varphi(A[\U(M)],^+\!\!A[\U(M)],B[\U(M)])$, $\varphi':= \varphi(A[M],^+\!\!A[M],B[M])$, $\theta_1 :=\theta(A[\U(M)],^+\!\!A[\U(M)])$, $\theta_2 := \theta(A[\U(M)],B[\U(M)])$, and $\theta_3 := \theta(^+\!\!A[\U(M)],B[\U(M)])$.
\par
$(2)$ If $\mathbb{Q}\subset A$, then $\CI(A[M],^+\!\!A[M])\cong \mathbb{Z}[M']\otimes_{\mathbb{Z}}\CI(A[\U(M)],^+\!\!A[\U(M)])$, where $M':=(M\setminus \U(M))\cup \{1\}$ is a positive submonoid of $M$.
\end{thm}
Using \cite[Theorem~4.12]{RS25} and \cite[Theorem~4.13]{RS25}, we further extend Theorems~\ref{Thm_1_Intro} and \ref{Thm_2_Intro} to the setting of monoid (not necessarily positive) discrete Hodge algebras, thereby establishing Theorems~\ref{Thm_3} and \ref{Thm_4}, respectively.

\section{Definitions and Basic Results}
{\it Throughout the paper, unless otherwise stated, all rings are
assumed to be commutative with multiplicative identity $1$, and all
monoids are assumed to be commutative, cancellative, and torsion-free
with identity element $1$.}
\subsection{Monoids}\label{sec:monoid}
We begin by recalling the standard terminology for monoids that will be
used throughout the paper, following \cite[Chapter 2]{B-G}.

\begin{defn}\label{sec-2:monoid}
A \emph{commutative monoid} is a non-empty set $M$ equipped with an
associative and commutative binary operation
$\mu : M \times M \rightarrow M$, written $\mu(x,y) = x\cdot y = xy$, and
possessing a neutral element $1 \in M$ satisfying $x\cdot 1 = x$ for all
$x \in M$. The monoid $M$ is \emph{cancellative} if $xy = zy$ implies
$x = z$ for all $x,y,z \in M$, and \emph{torsion-free} if, for
$x,y \in M$, $x^n = y^n$ for some positive integer $n$ implies $x = y$.
We write $\gp(M)$ for the group of fractions of $M$ (for its
construction and uniqueness, see \cite[page 50]{B-G}); a monoid $M$ is
cancellative if and only if the canonical map $M \to \gp(M)$ is
injective and a finitely generated cancellative monoid $M$ is
torsion-free if and only if $\gp(M)$ is torsion-free
(\cite[Section~2.A]{B-G}). The group of units of $M$ is denoted
$\U(M)$; $M$ is called \emph{positive} if $\U(M) = \{1\}$. A monoid is
\emph{affine} if it is finitely generated and isomorphic to a submonoid
of a free abelian group $\mathbb{Z}^d$ for some $d \geq 0$; among
commutative monoids, the affine ones are exactly those that are finitely
generated, cancellative, and torsion-free (\cite[page 49]{B-G}). A
subset $I \subset M$ is an \emph{ideal} of $M$ if $IM \subset I$, where
$IM := \{xm : x \in I,\, m \in M\}$; if $M \subset N$ is an extension of
monoids and $I$ is an ideal of $N$, then $I \cap M$ is automatically an
ideal of $M$. A proper ideal $\mathfrak{p}$ of $M$ is \emph{prime} if
$xy \in \mathfrak{p}$ implies $x \in \mathfrak{p}$ or
$y \in \mathfrak{p}$, for all $x,y \in M$. For an ideal $I$ of $M$, its
radical is $\Rad(I) := \{x \in M : x^n \in I \text{ for some } n \in
\mathbb{N}\}$, and $I$ is a \emph{radical ideal} if $I = \Rad(I)$.

We next record the notion of subintegrality for monoids. Let
$M \subset N$ be an extension of cancellative, torsion-free (ctf)
monoids, and for $x \in N$ write $xM := \{xm : m \in M\}$. The
extension $M \subset N$ is \emph{elementary subintegral} if
$N = M \cup xM$ for some $x \in N$ with $x^2, x^3 \in M$ (in which case
$N$ is again a monoid), and $M \subset N$ is \emph{subintegral} if $N$
is a union of submonoids obtained from $M$ by a finite succession of
elementary subintegral extensions. The largest subintegral extension of
$M$ inside $N$ is the \emph{subintegral closure} of $M$ in $N$, denoted
$_N^+M$, or simply $^+\!M$ when the ambient monoid is clear; $M$ is
\emph{subintegrally closed} in $N$ if $_N^+M = M$, equivalently, if
$x \in N$ with $x^2, x^3 \in M$ forces $x \in M$. The monoid $M$ is
\emph{seminormal} if it is subintegrally closed in $\gp(M)$. Finally,
for a submonoid $M$ of a commutative monoid $N$, the \emph{saturation}
(or \emph{integral closure}) of $M$ in $N$ is the submonoid
$\widetilde{M}_N := \{x \in N : x^n \in M \text{ for some } n \in
\mathbb{N}\}$; $M$ is \emph{saturated} in $N$ if $\widetilde{M}_N = M$.
The \emph{normalization} $\overline{M}$ of a cancellative monoid $M$ is
its integral closure in $\gp(M)$, and $M$ is \emph{normal} if
$\overline{M} = M$; every normal monoid is seminormal.
\end{defn}

\subsection{Ring Extensions and Monoid Algebras}

We now collect the ring-theoretic notions.
\begin{defn}\label{Defn_Pic}
For a commutative ring $A$, we write $\U(A)$ for its group of units and
$\Pic(A)$ for its \emph{Picard group}, the group of isomorphism classes
of rank-one projective $A$-modules under $\otimes_A$; when $A$ is a
polynomial ring, $\Pic(A)$ has been studied extensively in \cite{JC94}.
A ring homomorphism $f : A \to B$ induces group homomorphisms
$\U(f) : \U(A) \to \U(B)$, $\U(f)(a) = f(a)$, and
$\Pic(f) : \Pic(A) \to \Pic(B)$, $\Pic(f)([P]) := [P \otimes_A B]$; one
checks readily that $\U$ and $\Pic$ are functors from the category of
rings to the category of abelian groups. The \emph{nilradical} of $A$,
denoted $\Nil(A)$, is the radical of the zero ideal,
$\Nil(A) := \Rad(0) = \{x \in A : x^n = 0 \text{ for some } n \geq 1\}$.
\end{defn}

\begin{defn}\label{Defn_CI}
Let $A \subset B$ be an extension of rings. Under multiplication, the
set of $A$-submodules of $B$ forms a commutative monoid with identity
element $A$. We write $\CI(A,B)$ for the group of invertible elements
of this monoid, and refer to its elements as \emph{invertible
$A$-submodules of $B$}.
\end{defn}

\begin{defn}\label{Defn_Ring_Extn}
Subintegrality for ring extensions is defined as follows. Let
$A \subset B$ be commutative rings with $B$ integral over $A$.
Following Traverso \cite{Traverso1970}, the \emph{subintegral closure}
of $A$ in $B$ is
\[
  {}_B^+A \;=\; \bigl\{\, b \in B \;\big|\; \forall\,\mathfrak{p} \in
  \Spec(A),\ b_{\mathfrak{p}} \in A_{\mathfrak{p}} +
  J(B_{\mathfrak{p}}) \,\bigr\},
\]
where $J(B_{\mathfrak{p}})$ denotes the Jacobson radical of
$B_{\mathfrak{p}}$; we abbreviate ${}_B^+A$ by $^+\!\!A$ when the
ambient extension is clear from context. The ring $A$ is
\emph{subintegrally closed} in $B$ if $A = {}_B^+A$, and the extension
$A \subset B$ is \emph{subintegral} if $B = {}_B^+A$. 
A ring A is called seminormal if it is reduced and subintegrally closed in $\PQF(A):= \prod_{\mathfrak{p}}\QF(A/\mathfrak{p})$, where $\p$ runs through the minimal prime ideals of $A$ and $\QF(A/\mathfrak{p})$ is the quotient field of $A/\mathfrak{p}$ (see \cite{B-G}, page $154$).
Swan's formulation \cite{Swan1980}
instead calls an extension $A \subset B$ subintegral if $B$ is integral
over $A$, the induced map $\Spec(B) \to \Spec(A)$ is a bijection, and
for every $Q \in \Spec(B)$ the induced residue field extension
$k(A \cap Q) \to k(Q)$ is an isomorphism, where $k(Q) = B_Q/QB_Q$ and
$k(P) = A_P/PA_P$ for $P \in \Spec(A)$; the equivalence of the two
formulations is established in \cite[Section~2]{Swan1980}. An extension
$A \subset B$ is \emph{elementary subintegral} if $B = A[b]$ for some
$b \in B$ with $b^2, b^3 \in A$ and $A \subset B$ is subintegral if $B$
is a filtered union of subrings obtained from $A$ by a finite succession
of elementary subintegral extensions (\cite[Section~2]{Swan1980}). As
shown there, $A$ is subintegrally closed in $B$ if and only if every
$b \in B$ with $b^2, b^3 \in A$ already lies in $A$; an element
$b \in B$ is \emph{subintegral} over $A$ if the extension
$A \subset A[b]$ is subintegral (see \cite[page 117]{Singh1996}).
\end{defn}

\begin{defn}\label{Defn_Ring_Ext_Category}
The \emph{category of ring extensions}, denoted $\mathbf{Ring_{ext}}$, has as
objects the ring extensions $A \subset B$; a morphism from $A \subset B$
to $C \subset D$ is a ring homomorphism $f : B \to D$ restricting to a
ring homomorphism $f|_A : A \to C$ (denoted simply $f$ when no
confusion arises), and composition is the composition of ring
homomorphisms. Given a morphism
$p : (A \subset B) \to (C \subset D)$ in $\mathbf{Ring_{ext}}$, one defines
$\CI(p) : \CI(A,B) \to \CI(C,D)$ by $\CI(p)(N) := C p(N)$, the
$C$-module generated by $p(N)$; this makes $\mathcal{I}$ a functor from
$\mathbf{Ring_{ext}}$ to the category of abelian groups
(\cite[Definition~2.1]{Roberts and Singh}).
\end{defn}

\begin{defn}\label{Defn_Monoid_Algebra}
Given a commutative ring $A$ and a monoid $M$ written multiplicatively,
the \emph{monoid algebra} $A[M]$ is the free $A$-module with basis $M$:
every $f \in A[M]$ has a unique expression $f = \sum_{x \in M} f_x x$
with all but finitely many $f_x \in A$ equal to zero, and multiplication
is given by $fg = \sum_{x \in M} \bigl(\sum_{yz = x} f_y g_z\bigr) x$
(for details see \cite[Chapter~4, Section~4.B]{B-G}). If $I$ is an ideal
of $M$, we write $A[I]$ or $IA[M]$ for the ideal of $A[M]$ generated by
$I$.
\end{defn}

\begin{defn}\label{Defn_Hodge}
We recall the notion of a generalized discrete Hodge algebra.
If $R$ is a ring, $B := R[X_1, \ldots, X_n]$ a polynomial ring, and
$\mathfrak{a} \subset B$ an ideal generated by monomials, then
$A := B/\mathfrak{a}$ is called a \emph{discrete Hodge algebra}. More generally, if $M$ is a monoid and $I$ is an ideal of $M$, the ring
$A := R[M]/IR[M]$ is called a \emph{generalized discrete Hodge algebra}.
For instance, let $M$ be the submonoid of $\mathbb{N}^2$ generated by
$u^3, u^2v, uv^2, v^3$, and let $I$ be the ideal of $M$ generated by
$u^2v$ and $uv^2$. Then the corresponding generalized discrete Hodge
algebra is
\[
  A \;=\; R[u^3, u^2v, uv^2, v^3] \,/\, (u^2v,\, uv^2).
\]
\end{defn}

The relationship between the group of units, Picard group, and ideal class group is given by the following natural exact sequence.
\begin{thm}\cite[Theorem $2.4$]{Roberts and Singh}
\label{Roberts_Sq}
Let $A\subset B$ be an extension of rings. Then there exists a functorial exact sequence
{\small
\[\xymatrix{ 1 \ar@{->}[r] &\U(A) \ar@{->}[r]^{i} &\U(B) \ar@{->}[r]^{\theta} &\CI(A,B) \ar@{->}[r]^{\cl}
&\Pic(A)\ar@{->}[r]^{j} &\Pic(B)
}
\]
}
of abelian groups, where $i$ is an inclusion, $\theta(b) = Ab$, $\cl(I)$ is the class $[I]$ in $\Pic(A)$ and $j([I] = [I\otimes_{A}B]$.
\end{thm}

\begin{obs} \cite[Section~3]{Singh}\label{Obs_1}
Let $A \subset C \subset B$ be ring extensions. Then we have the inclusion $\CI(A, C) \subset \CI(A, B)$.  
Denote by $\varphi(A, C, B)$, or simply $\varphi$, the natural map $\varphi : \CI(A, B) \longrightarrow \CI(C, B)$ defined by $\varphi(I) = CI$. The sequence
\[
1 \longrightarrow \CI(A, C) \longrightarrow \CI(A, B) \xrightarrow{\varphi} \CI(C, B)
\]
is always exact. To see this, suppose $I \in \CI(A, B)$ with $\varphi(I) = C$, i.e., $CI = C$. Then $CI^{-1} = C$ as well, implying that both $I$ and $I^{-1}$ are $A$-submodules of $C$. Hence, $I \in \CI(A, C)$.
Furthermore, by \cite[Theorem~3.3]{Singh}, the map $\varphi$ is surjective if the extension $A \subset B$ is subintegral.
\end{obs}

\smallskip
\par
Let $A \subset C$ be an extension of $\mathbb{Q}$-algebras. In the case when the extension $A \subset C$ is subintegral, we recall the construction of a group homomorphism $\xi_{C/A} : C/A \to \CI(A, C)$, as described in \cite[Section~5]{Roberts and Singh}. For an element $c \in C$, define the $A[T]$-submodule
\[
I_{C/A}(c) := C[T] \cap A[[T]] e^{cT},
\]
where $T$ is an indeterminate. By \cite[Theorem~4.17 and Corollary~4.3]{Roberts and Singh}, this submodule $I_{C/A}(c)$ lies in $\CI(A[T], C[T])$.
Next, consider the $C$-algebra homomorphism  $C[T]\rightarrow C$ given by $T\mapsto 1$. This induces a group homomorphism
\[
\rho : \CI(A[T], C[T]) \to \CI(A, C).
\]
With this setup, the homomorphism $\xi_{C/A} : C/A \to \CI(A, C)$ is defined by
\[
\xi_{C/A}(\bar{c}) := \rho(I_{C/A}(c)),
\]
where $\bar{c}$ denotes the image of $c \in C$ in the quotient $C/A$.

\begin{lem}\cite[Theorem 2.3]{Reid Roberts Singh}\label{Iso_xi} 
    If $A\subset C$ is subintegral and $\BQ\subset A$, then $\xi_{C/A}$ is an isomorphism.
\end{lem}

\section{Invertible Modules over Monoid Algebras}
Let $A\subset B$ be an extension of rings and let $M$ be a commutative, cancellative, and torsion-free monoid. Also let $^+\!\!A$ be the subintegral closure of $A$ in $B$. The canonical map $\theta(A,B):\CI(A,B)\longrightarrow \CI(A[M],B[M])$ is given by $\theta(J)=JA[M]$ and it is a group homomorphism. Corresponding to the inclusions  $A\subset ^+\!\!A\subset B$, we get the inclusion map $i: \CI(A,^+\!\!A)\longrightarrow \CI(A,B)$ given by $J\longmapsto J$ and the map $\varphi(A,^+\!\!A,B) : \CI(A,B)\longrightarrow \CI(^+\!\!A,B)$ is given by $J\longmapsto J^+\!\!A$. Then we have the inclusions
$A[M] \subset { }^{+} A[M] \subset B[M].$ Similarly, we get the similar type of maps as above. Thus we have maps in the bottom row of the diagram in the next theorem.

\begin{thm}\label{Thm_1}
     Let $A\subset B$ be an extension of reduced rings and let $^+\!\!A$ denotes the subintegral closure of $A$ in $B$. Assume $M$ is a cancellative torsion-free monoid (not necessarily positive).
    \begin{enumerate}
        \item 
      If the natural map $\CI(^+\!\!A,B) \rightarrow \CI(^+\!\!A[\U(M)],B[\U(M)])$ is an isomorphism, then the following diagram 
{\small  
 \[
\begin{tikzcd}
1 \arrow[r] & \CI(A,^+\!\!A) \arrow[r, "i"] \arrow[d, "{\theta(A,^+\!\!A)}"'] & \CI(A,B) \arrow[r, "{\varphi(A,^+\!\!A,B)}"] \arrow[d, "{\theta(A,B)}"'] & \CI(^+\!\!A,B) \arrow[r] \arrow[d, "{       \theta(^+\!\!A,B)}" '] & 1 \\
1 \arrow[r] & \CI(A[M],^+\!\!A[M]) \arrow[r, " i' "]                                    & \CI(A[M],B[M]) \arrow[r, "\varphi' "]                                      & \CI(^+\!\!A[M],B[M]) \arrow[r]                               & 1
\end{tikzcd}
\]
}
is commutative with exact rows, where $\varphi' := \varphi(A[M],^+\!\!A[M],B[M])$ is defined above.

     \item 
 If $\mathbb{Q}\subset A$, then $\CI(A[M],^+\!\!A[M])\cong \mathbb{Z}[M]\otimes_{\mathbb{Z}}\CI(A,^+\!\!A).$
 \end{enumerate}
\end{thm}

\begin{proof}
$(1)$ Since all maps in the diagram are natural, the diagram is commutative.
We verify directly that each of the two squares commutes, by chasing an element through both composite maps.
First, we check commutativity of the left square.
Let $J \in \mathcal{I}(A,{}^+\!\!A)$, so $J$ is an $A$-submodule of ${}^+\!\!A$.
Going right then down:
\[
  \theta(A,B)\bigl(i(J)\bigr) \;=\; \theta(A,B)(J) \;=\; J A[M],
\]
where $JA[M]$ is the $A[M]$-submodule of $B[M]$ generated by $J$; here we have used $J \subset {}^+\!\!A \subset B$, so $J$ is regarded as a
subset of $B$ before extending to $A[M]$.
\par
Going down then right:
\[
  i'\bigl(\theta(A,{}^+\!\!A)(J)\bigr)
  \;=\; i'\bigl(JA[M]\bigr) \;=\; JA[M],
\]
where $JA[M]$ is first formed as the $A[M]$-submodule of ${}^+\!\!A[M]$
generated by $J$, and $i'$ simply regards this same set as a submodule of
the larger ring $B[M]$.
\par
 Hence
$\theta(A,B)\circ i \;=\; i'\circ \theta(A,{}^+\!\!A)$,
so the left square commutes.
\par
\medskip
Now, we show commutativity of the right square.
Let $J \in \mathcal{I}(A,B)$. Going right then down:
\[
  \theta({}^+\!\!A,B)\bigl(\varphi(A,{}^+\!\!A,B)(J)\bigr)
  \;=\; \theta({}^+\!\!A,B)\bigl(J\cdot {}^+\!\!A\bigr)
  \;=\; (J\cdot {}^+\!\!A)\cdot {}^+\!\!A[M]
  \;=\; J\cdot {}^+\!\!A[M],
\]
the last equality holding because ${}^+\!\!A \subset {}^+\!\!A[M]$, so
absorbing the extra factor of ${}^+\!\!A$ into ${}^+\!\!A[M]$ changes
nothing.
\par
Going down then right:
\[
  \varphi'\bigl(\theta(A,B)(J)\bigr)
  \;=\; \varphi'\bigl(JA[M]\bigr)
  \;=\; (JA[M])\cdot {}^+\!\!A[M]
  \;=\; J\cdot\bigl(A[M]\cdot {}^+\!\!A[M]\bigr).
\]
Since $A[M] \subset {}^+\!\!A[M]$, we have
\[
  \varphi'\bigl(\theta(A,B)(J)\bigr) \;=\; J\cdot {}^+\!\!A[M].
\]
Comparing the two computations, both composites send $J$ to the
${}^+\!\!A[M]$-submodule of $B[M]$ generated by $J$:
\[
  \theta({}^+\!\!A,B)\circ \varphi(A,{}^+\!\!A,B)
  \;=\; \varphi'\circ \theta(A,B),
\]
so the right square commutes as well.
\par
Since both squares commute, the entire diagram commutes.
\par
 As discussed in Observation~\ref{Obs_1}, the rows form exact sequences, except possibly at the rightmost terms. It now remains to show that the maps $\varphi(A, {^+\!\!A}, B)$ and $\varphi'$ are surjective. 
    Observe that ${^+\!\!A}$ is subintegrally closed in $B$ and by assumption the natural map $\CI({^+\!\!A}, B) \rightarrow \CI({^+\!\!A}[\U(M)], B[\U(M)])$ is an isomorphism, it follows from \cite[Theorem~3.1]{RS25} that the map $\theta({^+\!\!A}, B)$ is an isomorphism, and hence surjective. By the commutativity of the diagram, it is therefore enough to show that $\varphi(A, {^+\!\!A}, B)$ is surjective. This follows from \cite[Proposition~4.1]{Sadhu2015} by taking $C = {^+\!\!A}$ (see also \cite{Isc89} for analogous results in the context of Picard groups).
    
\smallskip
  \par
  $(2)$ 
   By Lemma~\ref{Iso_xi} (see also \cite[Theorem~5.6]{Roberts and Singh}), the natural map $\xi_{B/A}$ is defined and is an isomorphism if  $A\subset B$ is a subintegral extension of $\mathbb{Q}$-algebras. Hence by \cite[Lemma 5.3]{Roberts and Singh}, we have a commutative diagram
\[
\begin{tikzcd}
^+\!\!A/A \arrow[r, "\xi_{^+\!\!A/A}"] \arrow[d, "j"'] & \CI(A,^+\!\!A) \arrow[d, "{\theta(A,^+\!\!A)}"] \\
^+\!\!A[M]/A[M] \arrow[r, "\xi"]                         & \CI(A[M],^+\!\!A[M]),                             
\end{tikzcd}
\]
where $\xi:= \xi_{^+\!\!A[M]/A[M]}$. Since $A\subset ^+\!\!\!A$ is a subintegral extension, by \cite[Theorem~4.79]{B-G}, $A[M]\subset ^+\!\!\!A[M]$ is also a subintegral extension. Thus, by \cite[Theorem 2.3]{Reid Roberts Singh} (see also \cite[Main Theorem 5.6]{Roberts and Singh})  $\xi_{^+\!\!A/A}$ and $\xi$ are both isomorphisms.
Therefore, we have

$$\CI(A[M],^+\!\!\!A[M]) \cong ^+\!\!\!A[M]/A[M]\cong \BZ[M]\otimes_{\BZ}{^+\!\!A/A}\cong \BZ[M]\otimes_{\BZ}{\CI(A, ^+\!\!A)}.$$
\end{proof}

Let $A \subset B$ be an extension of rings, and let $M$ be a commutative, cancellative, and torsion-free monoid. Let ${^+\!\!A}$ denote the subintegral closure of $A$ in $B$. Consider the decomposition $M = M' \oplus \U(M)$, where $M' := (M \setminus \U(M)) \cup \{1\}$. The canonical group homomorphism
\[
\theta(A[\U(M)], B[\U(M)]): \CI(A[\U(M)], B[\U(M)]) \longrightarrow \CI(A[M], B[M])
\]
is defined by $\theta(J) = J A[M']$. 
From the inclusions $A[\U(M)] \subset {^+\!\!A[\U(M)]} \subset B[\U(M)]$, we obtain the natural maps 
  \[
  i: \CI(A[\U(M)], {^+\!\!A[\U(M)]}) \longrightarrow \CI(A[\U(M)], B[\U(M)]), \quad J \mapsto J,
  \]
  and the natural map
  \[
  \varphi(A[\U(M)], {^+\!\!A[\U(M)]}, B[\U(M)]): \CI(A[\U(M)], B[\U(M)]) \longrightarrow \CI({^+\!\!A[\U(M)]}, B[\U(M)]),
  \]
defined by $ J \mapsto J{^+\!\!A[\U(M)]}$.
Likewise, from the ring inclusions 
\[
A[M] \subset {^+\!\!A[M]} \subset B[M],
\]
we obtain analogous maps between the corresponding  ideal class groups. These form the bottom row of the diagram in the next theorem.

\begin{thm}\label{Thm_2}
     Let $A\subset B$ be an extension of rings and let $^+\!\!A$ denotes the subintegral closure of $A$ in $B$. Assume that $M$ is a cancellative torsion-free monoid (not necessarily positive). Then\\
    \par
$(1)$ the following diagram 

 {\scriptsize
 \[
\begin{tikzcd}
1 \arrow[r] & \CI(A[\U(M)],^+\!\!A[\U(M)]) \arrow[r, "i"] \arrow[d, "{\theta_1}"'] & \CI(A[\U(M)],B[\U(M)]) \arrow[r, "{\varphi}"] \arrow[d, "{\theta_2}"'] & \CI(^+\!\!A[\U(M)],B[\U(M)]) \arrow[r] \arrow[d, "{       \theta_3}" '] & 1 \\
1 \arrow[r] & \CI(A[M],^+\!\!A[M]) \arrow[r, "i' "]                                    & \CI(A[M],B[M]) \arrow[r, "\varphi' "]                                      & \CI(^+\!\!A[M],B[M]) \arrow[r]                               & 1
\end{tikzcd}
\]
}
is commutative with exact rows, where $\varphi:= \varphi(A[\U(M)],^+\!\!A[\U(M)],B[\U(M)])$, $\varphi':= \varphi(A[M],^+\!\!A[M],B[M])$, $\theta_1 :=\theta(A[\U(M)],^+\!\!A[\U(M)])$, $\theta_2 := \theta(A[\U(M)],B[\U(M)])$, and $\theta_3 := \theta(^+\!\!A[\U(M)],B[\U(M)])$ are defined above.\\
\par
$(2)$ If $\mathbb{Q}\subset A$, then $\CI(A[M],^+\!\!A[M])\cong \mathbb{Z}[M']\otimes_{\mathbb{Z}}\CI(A[\U(M)],^+\!\!A[\U(M)])$, where $M':=(M\setminus \U(M))\cup \{1\}$ is a positive submonoid of $M$.
\end{thm}
\begin{proof}
$(1)$
Since all maps in the diagram are natural, the diagram is commutative. We
verify this directly by chasing an element through both composites in
each square; throughout, all products of submodules are formed inside the
fixed ambient ring $B[M]$ (or the indicated subring), and we repeatedly use
the ring isomorphism
\[
  C[M] \;\cong\; C[\mathrm{U}(M)][M'] \;=\; C[\mathrm{U}(M)]\cdot C[M'],
  \qquad C = A \text{ or } {}^+\!\!A,
\]
which follows from the monoid decomposition $M = M' \oplus \mathrm{U}(M)$.
\par
\medskip
We first check the commutativity of the left square.
Let $J \in \mathcal{I}\bigl(A[\mathrm{U}(M)],{}^+\!\!A[\mathrm{U}(M)]\bigr)$.
Going right then down:
\[
  \theta_2\bigl(i(J)\bigr) \;=\; \theta_2(J) \;=\; J\cdot A[M'],
\]
this product being formed inside $B[M]$, since $J \subset {}^+\!\!A[\mathrm{U}(M)]
\subset B[\mathrm{U}(M)]$ is first regarded as an element of
$\mathcal{I}(A[\mathrm{U}(M)],B[\mathrm{U}(M)])$ via $i$, and then
$\theta_2$ is applied.
\par
Going down then right:
\[
  i'\bigl(\theta_1(J)\bigr) \;=\; i'\bigl(J\cdot A[M']\bigr) \;=\; J\cdot A[M'],
\]
where $J\cdot A[M']$ is first formed as a submodule of ${}^+\!\!A[M]$, and $i'$ merely regards this same submodule as sitting inside the larger ring $B[M]$.
\par
 Hence
\[
  \theta_2 \circ i \;=\; i' \circ \theta_1,
\]
so the left square commutes.
\par
\medskip
Now, we show the commutativity of the right square.
Let $J \in \mathcal{I}\bigl(A[\mathrm{U}(M)],B[\mathrm{U}(M)]\bigr)$.
Going right then down:
\[
  \theta_3\bigl(\varphi(J)\bigr)
  = \theta_3\bigl(J\cdot {}^+\!\!A[\mathrm{U}(M)]\bigr)
  = \bigl(J\cdot {}^+\!\!A[\mathrm{U}(M)]\bigr)\cdot {}^+\!\!A[M']
  \;=\; J\cdot\bigl({}^+\!\!A[\mathrm{U}(M)]\cdot {}^+\!\!A[M']\bigr)
  \;=\; J\cdot {}^+\!\!A[M],
\]
where the last equality uses the fact 
${}^+\!\!A[\mathrm{U}(M)]\cdot {}^+\!\!A[M'] = {}^+\!\!A[M]$.
\par
Going down then right:
\[
  \varphi'\bigl(\theta_2(J)\bigr)
  \;=\; \varphi'\bigl(J\cdot A[M']\bigr)
  \;=\; \bigl(J\cdot A[M']\bigr)\cdot {}^+\!\!A[M]
  \;=\; J\cdot\bigl(A[M']\cdot {}^+\!\!A[M]\bigr).
\]
Since $A[M'] \subset {}^+\!\!A[M]$, we have
\[
  \varphi'\bigl(\theta_2(J)\bigr) \;=\; J\cdot {}^+\!\!A[M].
\]
Comparing the two computations, both composites send $J$ to the
${}^+\!\!A[M]$-submodule of $B[M]$ generated by $J$:
\[
  \theta_3 \circ \varphi \;=\; \varphi' \circ \theta_2,
\]
so the right square commutes as well.
\par
Since both squares commute, the entire diagram is commutative.
\par
 The rows are exact sequences, except possibly at the rightmost terms (see Observation~\ref{Obs_1}). To complete the proof this part, it remains to show that the maps $\varphi$ and $\varphi'$ are surjective. 
    Observing that ${^+\!\!A}$ is subintegrally closed in $B$, so it follows from 
     \cite[Theorem~3.3~(2)]{RS25} that the map $\theta_3 := \theta(^+\!\!A[\U(M)],B[\U(M)])$ is an isomorphism and therefore surjective. By the commutativity of the diagram, it suffices to show that the map $\varphi$ is surjective. This surjectivity follows from \cite[Proposition~4.1]{Sadhu2015}, upon taking $C = {^+\!\!A[\U(M)]}$.
     
\smallskip
\par
   $(2)$ By Lemma~\ref{Iso_xi} (see also \cite[Theorem~5.6]{Roberts and Singh}), the natural map $\xi_{B/A}$ is defined and is an isomorphism when $A \subset B$ is a subintegral extension of $\mathbb{Q}$-algebras. Since $A\subset ^+\!\!A$ is subintegral, by \cite[Theorem~4.79]{B-G} the extension $A[\U(M)] \subset {^+\!\!A[\U(M)]}$ is subintegral. Thus, it follows from \cite[Lemma~5.3]{Roberts and Singh} that we have a commutative diagram
\[
\begin{tikzcd}
\frac{^+\!\!A[\U(M)]}{A[\U(M)]} \arrow[r, "\xi"] \arrow[d, "j"'] & \CI(A[\U(M)],^+\!\!A[\U(M)]) \arrow[d, "{\theta_1}"] \\
\frac{^+\!\!A[M]}{A[M]} \arrow[r, "\xi'"]                         & \CI(A[M],^+\!\!A[M]),                             
\end{tikzcd}
\]
where $\xi:= \xi_{^+\!\!A[\U(M)]/A[\U(M)]}$ and $\xi':= \xi_{^+\!\!A[M]/A[M]}$. Since $A\subset ^+\!\!\!A$ is a subintegral extension, by \cite[Theorem~4.79]{B-G}, $A[M]\subset ^+\!\!\!A[M]$ and $A[\U(M)] \subset {^+\!\!A[\U(M)]}$ are also a subintegral extensions. Thus, by \cite[Theorem 2.3]{Reid Roberts Singh} (see also \cite[Main Theorem 5.6]{Roberts and Singh})  $\xi$ and $\xi'$ are both isomorphisms.
Therefore, we have
 \[
 \begin{split}
\CI(A[M],^+\!\!\!A[M]) 
   &\cong ^+\!\!\!A[M]/A[M] \ \ (\text{Since $\xi'$ is an isomorphism})\\
   & \cong \BZ[M]\otimes_{\BZ}{^+\!\!A/A}\\
   &\cong \BZ[M'\oplus \U(M)]\otimes_{\BZ}{^+\!\!A/A}\\ 
   &\cong \BZ[M']\otimes_{\BZ}\BZ[\U(M)]\otimes_{\BZ}{^+\!\!A/A} \ \ (\text{By \cite[Proposition~4.15]{B-G}})\\
   &\cong \BZ[M']\otimes_{\BZ}\left(\BZ[\U(M)]\otimes_{\BZ}{^+\!\!A/A}\right) \\
   &\cong \BZ[M']\otimes_{\BZ} \frac{^+\!\!A[\U(M)]}{A[\U(M)]} \\
   &\cong  \BZ[M']\otimes_{\BZ} \CI(A[\U(M)],^+\!\!A[\U(M)]) \ \ (\text{Since $\xi$ is an isomorphism}).
 \end{split}
 \]
\end{proof}

\section{Invertible Modules over Generalized Discrete Hodge Algebras}

Let $A\subset B$ be an extension of rings and let $M$ be a commutative, cancellative, and torsion-free monoid. Also let $^+\!\!A$ be the subintegral closure of $A$ in $B$. The canonical map $\CI(A,B)\longrightarrow \CI(A[M],B[M])$ is given by $J\mapsto JA[M]$ and this map induces the natural canonical map $\theta(A,B):\CI(A,B)\longrightarrow\CI\left(\frac{A[M]}{IA[M]},\frac{B[M]}{IB[M]}\right)$ and it is a group homomorphism. Corresponding to the inclusions  $A\subset ^+\!\!A\subset B$, we get the inclusion map $i: \CI(A,^+\!\!A)\longrightarrow \CI(A,B)$ given by $J\longmapsto J$ and the map $\varphi(A,^+\!\!A,B) : \CI(A,B)\longrightarrow \CI(^+\!\!A,B)$ is given by $J\longmapsto J^+\!\!A$. For a radical ideal $I$ in $M$ and looking at bases we have the inclusions of rings
$$
\frac{A[M]}{I A[M]} \subset \frac{{ }^{+} A[M]}{I^{+} A[M]} \subset \frac{B[M]}{I B[M]}.
$$ Similarly, we get the similar type of maps as above. Thus we have maps in the bottom row of the diagram in the next theorem.

\begin{thm}\label{Thm_3}
     Let $A\subset B$ be an extension of reduced rings and let $^+\!\!A$ denotes the subintegral closure of $A$ in $B$. Assume that $M$ is a cancellative torsion-free monoid (not necessarily positive). Assume that $M$ is affine and let $I$ be a radical ideal in $M$.
    \par
$(1)$ If the natural map $\CI(^+\!\!A, B)\rightarrow \CI\left(^+\!\!A[\U(M), B[\U(M)]\right)$ is an isomorphism, then the following diagram 

 {\small
 \[
\begin{tikzcd}
1 \arrow[r] & \CI(A,^+\!\!A) \arrow[r, "i"] \arrow[d, "{\theta(A,^+\!\!A)}"'] & \CI(A,B) \arrow[r, "{\varphi(A,^+\!\!A,B)}"] \arrow[d, "{\theta(A,B)}"'] & \CI(^+\!\!A,B) \arrow[r] \arrow[d, "{       \theta(^+\!\!A,B)}" '] & 1 \\
1 \arrow[r] & \CI\left(\frac{A[M]}{IA[M]},\frac{^+\!\!A[M]}{IA[M]}\right) \arrow[r, "i'' "]                                    & \CI\left(\frac{A[M]}{IA[M]},\frac{B[M]}{IB[M]}\right) \arrow[r, "\varphi' "]                                      & \CI\left(\frac{^+\!\!A[M]}{IA[M]},\frac{B[M]}{IB[M]}\right) \arrow[r]                               & 1
\end{tikzcd}
\]
}
is commutative with exact rows, where $\varphi' := \varphi\left(\frac{A[M]}{IA[M]},\frac{^+\!\!A[M]}{IA[M]},\frac{A[M]}{IA[M]}\right)$ is defined above.\\
\par
$(2)$ If $\mathbb{Q}\subset A$, then $\CI(\frac{A[M]}{IA[M]},\frac{^+\!\!A[M]}{I^+\!\!A[M]})
\cong\frac{\mathbb{Z}[M]}{I\mathbb{Z}[M]}\otimes_{\mathbb{Z}}\CI(A,^+\!\!A)$.
\end{thm}

\begin{proof}
$(1)$
Since all maps in the diagram are natural, the diagram is commutative. We
verify this directly by chasing an element through both composites in
each square. Throughout, write $\pi_A, \pi_{{}^+\!\!A}, \pi_B$ for the
quotient maps $A[M]\to A[M]/IA[M]$, ${}^+\!\!A[M]\to {}^+\!\!A[M]/I\,{}^+\!\!A[M]$,
and $B[M]\to B[M]/IB[M]$ respectively; these are compatible with the
inclusions $A[M]\subset {}^+\!\!A[M]\subset B[M]$, inducing ring
homomorphisms
\[
  \frac{A[M]}{IA[M]} \longrightarrow \frac{{}^+\!\!A[M]}{I\,{}^+\!\!A[M]}
  \longrightarrow \frac{B[M]}{IB[M]}.
\]

\medskip
To check the commutativity of the left square,
let $J \in \mathcal{I}(A,{}^+\!\!A)$. Going right then down:
\[
  \theta(A,B)\bigl(i(J)\bigr) \;=\; \theta(A,B)(J)
  \;=\; \pi_B\bigl(JA[M]\bigr),
\]
where $JA[M]$ is formed inside $B[M]$, since
$J\subset {}^+\!\!A\subset B$.
\par
Going down then right:
\[
  i''\bigl(\theta(A,{}^+\!\!A)(J)\bigr)
  \;=\; i''\bigl(\pi_{{}^+\!\!A}(JA[M])\bigr),
\]
where $JA[M]$ is first formed inside ${}^+\!\!A[M]$.
Since ${}^+\!\!A[M] \subset B[M]$, the submodule $JA[M]$ is identical as
a subset of $B[M]$ whether formed inside ${}^+\!\!A[M]$ or directly
inside $B[M]$. By compatibility of the quotient maps, applying $i''$
after $\pi_{{}^+\!\!A}$ agrees with applying $\pi_B$ directly, so
\[
  i''\bigl(\pi_{{}^+\!\!A}(JA[M])\bigr) \;=\; \pi_B\bigl(JA[M]\bigr).
\]
Hence $\theta(A,B)\circ i = i''\circ \theta(A,{}^+\!\!A)$, and thus the left
square commutes.
\par
\medskip
Now to show the commutativity of the right square.
Let $J \in \mathcal{I}(A,B)$. Going right then down:
\[
  \theta({}^+\!\!A,B)\bigl(\varphi(A,{}^+\!\!A,B)(J)\bigr)
  \;=\; \theta({}^+\!\!A,B)\bigl(J\cdot {}^+\!\!A\bigr)
  \;=\; \pi_B\bigl((J\cdot {}^+\!\!A)\cdot {}^+\!\!A[M]\bigr)
  \;=\; \pi_B\bigl(J\cdot {}^+\!\!A[M]\bigr),
\]
the last equality since ${}^+\!\!A \subset {}^+\!\!A[M]$, so
$(J\cdot {}^+\!\!A)\cdot {}^+\!\!A[M]
= J\cdot {}^+\!\!A[M]$.
\par
Going down then right:
\[
  \varphi'\bigl(\theta(A,B)(J)\bigr)
  \;=\; \varphi'\bigl(\pi_B(JA[M])\bigr)
  \;=\; \pi_B(JA[M])\cdot \pi_B({}^+\!\!A[M])
  \;=\; \pi_B\bigl(JA[M]\cdot {}^+\!\!A[M]\bigr),
\]
where the middle equality is the definition of $\varphi'$.
Since $A[M] \subset {}^+\!\!A[M]$, we have
\[
  \varphi'\bigl(\theta(A,B)(J)\bigr) \;=\; \pi_B\bigl(J\cdot {}^+\!\!A[M]\bigr).
\]
Comparing the two computations, both composites send $J$ to
$\pi_B\bigl(J\cdot {}^+\!\!A[M]\bigr)$:
\[
  \theta({}^+\!\!A,B)\circ \varphi(A,{}^+\!\!A,B)
  \;=\; \varphi' \circ \theta(A,B),
\]
so the right square commutes as well.
\par
Since both squares commute, the entire diagram commutes.
\par
As discussed in Observation~\ref{Obs_1}, the rows form exact sequences, except possibly at the rightmost positions. To complete the argument, it remains to show that the maps $\varphi(A, {^+\!\!A}, B)$ and $\varphi'$ are surjective. Let $M' := (M \setminus \U(M)) \cup \{1\}$, which is a positive submonoid of $M$. Since ${^+\!\!A}$ is subintegrally closed in $B$, it follows from \cite[Lemma~4.11]{RRS} that the ring $\frac{{^+\!\!A}[M']}{I{^+\!\!A}[M']}$ is subintegrally closed in $\frac{B[M']}{IB[M']}$. 
Moreover, by assumption, the natural map 
\[
\CI({^+\!\!A}, B) \longrightarrow \CI({^+\!\!A}[\U(M)], B[\U(M)])
\]
is an isomorphism. Then, by \cite[Theorem~4.12~(2)]{RS25}, the natural map
\[
\theta({^+\!\!A}, B): \CI({^+\!\!A}, B) \longrightarrow \CI\left(\frac{{^+\!\!A}[M]}{I{^+\!\!A}[M]}, \frac{B[M]}{IB[M]}\right)
\]
is also an isomorphism, and hence surjective.
Using the commutativity of the diagram, it now suffices to show that $\varphi(A, {^+\!\!A}, B)$ is surjective. This follows from \cite[Proposition~4.1]{Sadhu2015} by taking $C = {^+\!\!A}$.
\smallskip
\par
$(2)$ In \cite{Roberts and Singh}, the natural map $\xi_{B/A}$ is defined and shown to be an isomorphism whenever $A \subset B$ is a subintegral extension of $\mathbb{Q}$-algebras. Consequently, by \cite[Lemma~5.3]{Roberts and Singh}, we obtain the following commutative diagram
\[
\begin{tikzcd}
\frac{^+\!\!A}{A} \arrow[r, "\xi_{^+\!\!A/A}"] \arrow[d, "j"'] & \CI(A,^+\!\!A) \arrow[d, "{\theta(A,^+\!\!A)}"] \\
\frac{^+\!\!A[M]}{I^+\!\!A[M]}/\frac{A[M]}{IA[M]} \arrow[r, "\xi"]                         & \CI(\frac{A[M]}{IA[M]},\frac{^+\!\!A[M]}{I^+\!\!A[M]}),                             
\end{tikzcd}
\]
where $\xi := \xi_{\frac{{^+\!\!A}[M]}{I {^+\!\!A}[M]} \big/ \frac{A[M]}{I A[M]}}$. Since $A \subset {^+\!\!A}$ is a subintegral extension, it follows that the extension $\frac{A[M]}{IA[M]} \subset \frac{{^+\!\!A}[M]}{I {^+\!\!A}[M]}$ is also subintegral. Hence, by \cite[Theorem~2.3]{Reid Roberts Singh}, both maps $\xi_{{^+\!\!A}/A}$ and $\xi$ are isomorphisms.
Therefore, we obtain the isomorphism
\[
\CI\left(\frac{A[M]}{IA[M]}, \frac{{^+\!\!A}[M]}{I {^+\!\!A}[M]}\right)
\cong \frac{{^+\!\!A}[M]/I {^+\!\!A}[M]}{A[M]/IA[M]}.
\]
Moreover, we also have
  \[
 \begin{split}
\frac{\mathbb{Z}[M]}{I\mathbb{Z}[M]}\otimes_{\mathbb{Z}}\CI(A,^+\!\!A)
&\cong \frac{\mathbb{Z}[M]}{I\mathbb{Z} [M]}\otimes_{\mathbb{Z}}\frac{^+\!\!A}{A}  \ \ \text{(Since $\xi_{^+\!\!A/A}$ is an isomorphism)}\\ 
  &\cong \frac{\frac{^+\!\!A}{A}[M]}{I(\frac{^+\!\!A}{A}[M])}  \\
   &\cong \frac{^+\!\!A[M]/A[M]}{I\frac{^+\!\!A[M]}{A[M]}} \\
   &\cong \frac{^+\!\!A[M]/A[M]}{I^+\!\!A[M]/IA[M]} \ \ (\text{By \cite[Remark~4.24 (1)]{RRS}})\\
   &\cong \frac{^+\!\!A[M]/I^+\!\!A[M]}{A[M]/IA[M]}\  \
   (\text{By \cite[Remark~4.24 (2)]{RRS}}) \\
   &\cong \CI(\frac{A[M]}{IA[M]},\frac{^+\!\!A[M]}{I^+\!\!A[M]})  \ \ \text{(Since $\xi$ is an isomorphism)}.
 \end{split}
 \]
Hence, we get $\CI\left(\frac{A[M]}{IA[M]},\frac{^+\!\!A[M]}{I^+\!\!A[M]}\right)
\cong\frac{\mathbb{Z}[M]}{I\mathbb{Z}[M]}\otimes_{\mathbb{Z}}\CI(A,^+\!\!A)$.               
\end{proof}

\medskip
Let $A \subset B$ be an extension of rings, and let $M$ be a commutative, cancellative, torsion-free monoid. Let ${^+\!\!A}$ denote the subintegral closure of $A$ in $B$. Define $M' := (M \setminus \U(M)) \cup \{1\}$ so that $M = M' \oplus \U(M)$. The canonical map
\[
\CI(A[\U(M)], B[\U(M)]) \longrightarrow \CI(A[\U(M)][M'], B[\U(M)][M']) = \CI(A[M], B[M])
\]
is given by $J \mapsto J A[M']$. This induces the natural group homomorphism
\[
\theta(A[\U(M)], B[\U(M)]): \CI(A[\U(M)], B[\U(M)]) \longrightarrow \CI\left( \frac{A[M]}{I A[M]}, \frac{B[M]}{I B[M]} \right).
\]
Corresponding to the inclusions $A[\U(M)] \subset {^+\!\!A[\U(M)]} \subset B[\U(M)]$, we obtain the inclusion map
\[
i: \CI(A[\U(M)], {^+\!\!A[\U(M)]}) \longrightarrow \CI(A[\U(M)], B[\U(M)])
\]
given by $J \mapsto J$, and the map
\[
\varphi(A[\U(M)], {^+\!\!A[\U(M)]}, B[\U(M)]): \CI(A[\U(M)], B[\U(M)]) \longrightarrow \CI({^+\!\!A[\U(M)]}, B[\U(M)])
\]
defined by $J \mapsto J {^+\!\!A[\U(M)]}$.
For a radical ideal $I$ of $M$, we have the natural inclusions of rings:
\[
\frac{A[M]}{I A[M]} \subset \frac{{^+\!\!A[M]}}{I {^+\!\!A[M]}} \subset \frac{B[M]}{I B[M]}.
\]
Similar maps arise in this context, and thus we obtain the maps forming the bottom row of the diagram in the next theorem.
\begin{thm}\label{Thm_4}
     Let $A\subset B$ be an extension of rings and let $^+\!\!A$ denotes the subintegral closure of $A$ in $B$. Assume that $M$ is a cancellative torsion-free monoids (not necessarily positive). Let $I$ be a radical ideal in $M$. Then
   \par  
     $(1)$ the following diagram 
 {\scriptsize
 \[
\begin{tikzcd}
1 \arrow[r] & \CI(A[\U(M)],^+\!\!A[\U(M)]) \arrow[r, "i"] \arrow[d, "{\theta_1}"'] & \CI(A[\U(M)],B[\U(M)]) \arrow[r, "{\varphi}"] \arrow[d, "{\theta_2}"'] & \CI(^+\!\!A[\U(M)],B[\U(M)]) \arrow[r] \arrow[d, "{       \theta_3}" '] & 1 \\
1 \arrow[r] & \CI\left(\frac{A[M]}{IA[M]},\frac{^+\!\!A[M]}{IA[M]}\right) \arrow[r, "i'"]                                    & \CI\left(\frac{A[M]}{IA[M]},\frac{B[M]}{IB[M]}\right) \arrow[r, "\varphi' "]                                      & \CI\left(\frac{^+\!\!A[M]}{IA[M]},\frac{B[M]}{IB[M]}\right) \arrow[r]                               & 1
\end{tikzcd}
\]
}
is commutative with exact rows, where $\varphi:= \varphi(A[\U(M)],^+\!\!A[\U(M)],B[\U(M)])$, $\varphi' := \varphi\left(\frac{A[M]}{IA[M]},\frac{^+\!\!A[M]}{IA[M]},\frac{A[M]}{IA[M]}\right)$, $\theta_1 :=\theta(A[\U(M)],^+\!\!A[\U(M)])$, $\theta_2 := \theta(A[\U(M)],B[\U(M)])$, and $\theta_3 := \theta(^+\!\!A[\U(M)],B[\U(M)])$ are defined above.\\
\par
$(2)$ If $\mathbb{Q}\subset A$, then $\CI(\frac{A[M]}{IA[M]},\frac{^+\!\!A[M]}{I^+\!\!A[M]})
\cong\frac{\mathbb{Z}[M']}{I\mathbb{Z}[M']}\otimes_{\mathbb{Z}}\CI(A[\U(M)],^+\!\!A[\U(M)])$, where $M':=(M\setminus \U(M))\cup \{1\}$ is a positive submonoid of $M$.
\end{thm}

\begin{proof}
$(1)$
Since all maps in the diagram are natural, the diagram is commutative. We
verify this directly by chasing an element through both composites in
each square. Throughout, all products of submodules occurring inside a
ring extension of $\mathrm{U}(M)$-monoid rings are formed inside the
fixed ambient ring $B[M]$ (or the indicated subring), and we use two below facts.
\par
\smallskip
Since
$M = M' \oplus \mathrm{U}(M)$, for any ring $C \in \{A, {}^+\!\!A\}$ there
is a ring isomorphism
\[
  C[M] \;\cong\; C[\mathrm{U}(M)][M'] \;=\; C[\mathrm{U}(M)]\cdot C[M'].
\]

\smallskip
Write
$\pi_A, \pi_{{}^+\!\!A}, \pi_B$ for the quotient maps
$A[M]\to A[M]/IA[M]$, ${}^+\!\!A[M]\to {}^+\!\!A[M]/I\,{}^+\!\!A[M]$, and
$B[M]\to B[M]/IB[M]$ respectively. Since $A[M]\subset {}^+\!\!A[M]\subset
B[M]$ and $IA[M]\subset I\,{}^+\!\!A[M]\subset IB[M]$, these are
compatible, inducing ring homomorphisms
\[
  \frac{A[M]}{IA[M]} \longrightarrow \frac{{}^+\!\!A[M]}{I\,{}^+\!\!A[M]}
  \longrightarrow \frac{B[M]}{IB[M]}.
\]

\medskip
 To show the commutativity of the left square, let $J \in \mathcal{I}\bigl(A[\mathrm{U}(M)],{}^+\!\!A[\mathrm{U}(M)]\bigr)$.
Going right then down:
\[
  \theta_2\bigl(i(J)\bigr) \;=\; \theta_2(J) \;=\; \pi_B\bigl(J\cdot A[M']\bigr),
\]
where $J\cdot A[M']$ is formed inside $B[M]$.

Going down then right:
\[
  i'\bigl(\theta_1(J)\bigr) \;=\; i'\Bigl(\pi_{{}^+\!\!A}\bigl(J\cdot A[M']\bigr)\Bigr),
\]
where $J\cdot A[M']$ is first formed inside ${}^+\!\!A[M]$, and $i'$ is
the induced inclusion by $\frac{{}^+\!\!A[M]}{I\,{}^+\!\!A[M]}
\hookrightarrow \frac{B[M]}{IB[M]}$.
Since ${}^+\!\!A[M]\subset B[M]$, the submodule $J\cdot A[M']$ is
identical as a subset of $B[M]$ whether formed inside ${}^+\!\!A[M]$ or
directly inside $B[M]$; applying $i'$ after $\pi_{{}^+\!\!A}$
agrees with applying $\pi_B$ directly. Hence
\[
  i'\bigl(\pi_{{}^+\!\!A}(J\cdot A[M'])\bigr) \;=\; \pi_B\bigl(J\cdot A[M']\bigr),
\]
so $\theta_2\circ i = i'\circ \theta_1$, and the left square commutes.

\medskip
Now we show the commutativity of the right square.
Let $J \in \mathcal{I}\bigl(A[\mathrm{U}(M)],B[\mathrm{U}(M)]\bigr)$.
Going right then down:
\[
  \theta_3\bigl(\varphi(J)\bigr)
  \;=\; \theta_3\bigl(J\cdot {}^+\!\!A[\mathrm{U}(M)]\bigr)
  \;=\; \pi_B\Bigl(\bigl(J\cdot {}^+\!\!A[\mathrm{U}(M)]\bigr)\cdot {}^+\!\!A[M']\Bigr)
  \;=\; \pi_B\Bigl(J\cdot\bigl({}^+\!\!A[\mathrm{U}(M)]\cdot {}^+\!\!A[M']\bigr)\Bigr),
\]
which by above observed fact with $C = {}^+\!\!A$ equals $\pi_B\bigl(J\cdot {}^+\!\!A[M]\bigr)$.
\par
Going down then right:
\[
  \varphi'\bigl(\theta_2(J)\bigr)
  \;=\; \varphi'\Bigl(\pi_B\bigl(J\cdot A[M']\bigr)\Bigr)
  \;=\; \pi_B\bigl(J\cdot A[M']\bigr)\cdot \pi_B\bigl({}^+\!\!A[M]\bigr)
  \;=\; \pi_B\Bigl(\bigl(J\cdot A[M']\bigr)\cdot {}^+\!\!A[M]\Bigr).
\]
 Since $A[M']\subset {}^+\!\!A[M]$, we have 
\[
  \varphi'\bigl(\theta_2(J)\bigr) \;=\; \pi_B\bigl(J\cdot {}^+\!\!A[M]\bigr).
\]
Comparing the two computations, both composites send $J$ to
$\pi_B\bigl(J\cdot {}^+\!\!A[M]\bigr)$:
\[
  \theta_3 \circ \varphi \;=\; \varphi' \circ \theta_2,
\]
so the right square commutes as well.
\par
Since both squares commute, the entire diagram is commutative.
\par
 As discussed in Observation~\ref{Obs_1}, the rows form exact sequences, except possibly at the rightmost positions. To complete the argument, it remains to show that the maps $\varphi$ and $\varphi'$ are surjective.
Let $M' := (M \setminus \U(M)) \cup \{1\}$, which is a positive submonoid of $M$. Since ${^+\!\!A}$ is subintegrally closed in $B$, then by \cite[Theorem~4.13~(1)(c)]{RS25} it follows that the natural map
\[
\theta_3: \CI({^+\!\!A[\U(M)]}, B[\U(M)]) \longrightarrow \CI\left(\frac{{^+\!\!A}[M]}{I {^+\!\!A}[M]}, \frac{B[M]}{IB[M]}\right)
\]
is an isomorphism, and hence surjective.
Using the commutativity of the diagram, it now suffices to show that $\varphi$ is surjective. This surjectivity of $\varphi$ follows from \cite[Proposition~4.1]{Sadhu2015} by taking $C = {^+\!\!A[\U(M)]}$. 
\smallskip
\par
$(2)$ In \cite{Roberts and Singh}, the natural map $\xi_{B/A}$ is defined and shown to be an isomorphism whenever $A \subset B$ is a subintegral extension of $\mathbb{Q}$-algebras. Since $A \subset {^+\!\!A}$ is a subintegral extension, it follows from \cite[Theorem~4.79]{B-G} that the extension $A[\U(M)] \subset {^+\!\!A[\U(M)]}$ is also subintegral. Therefore, by \cite[Lemma~5.3]{Roberts and Singh}, we obtain a commutative diagram
\[
\begin{tikzcd}
\frac{^+\!\!A[\U(M)]}{A[\U(M)]} \arrow[r, "\xi_{^+\!\!A/A}"] \arrow[d, "j"'] & \CI(A[\U(M)],^+\!\!A[\U(M)]) \arrow[d, "{\theta_1}"] \\
\frac{^+\!\!A[M]}{I^+\!\!A[M]}/\frac{A[M]}{IA[M]} \arrow[r, "\xi"]                         & \CI\left(\frac{A[M]}{IA[M]},\frac{^+\!\!A[M]}{I^+\!\!A[M]}\right),                             
\end{tikzcd}
\]
where $\xi := \xi_{{^+\!\!A[\U(M)]}/A[\U(M)]}$ and $\xi' := \xi_{{^+\!\!A[M]}/A[M]}$. Since $A \subset {^+\!\!A}$ is a subintegral extension, it follows from \cite[Theorem~4.79]{B-G} that the extension $A[\U(M)] \subset {^+\!\!A[\U(M)]}$ is subintegral. Moreover, the extension $\frac{A[M]}{IA[M]} \subset \frac{{^+\!\!A}[M]}{I{^+\!\!A}[M]}$ is also subintegral. Hence, by \cite[Theorem~2.3]{Reid Roberts Singh} (see also \cite[Main Theorem~5.6]{Roberts and Singh}), both maps $\xi$ and $\xi'$ are isomorphisms. 
Therefore, we obtain the isomorphism
\[
\CI\left(\frac{A[M]}{IA[M]}, \frac{{^+\!\!A}[M]}{I {^+\!\!A}[M]}\right)
\cong \frac{{^+\!\!A}[M]/I {^+\!\!A}[M]}{A[M]/IA[M]}.
\]
Moreover, we also have
  \[
 \begin{split}
\frac{\mathbb{Z}[M']}{I\mathbb{Z}[M']}\otimes_{\mathbb{Z}}\CI(A[\U(M)],^+\!\!A[\U(M)])
&\cong \frac{\mathbb{Z}[M']}{I\mathbb{Z} [M']}\otimes_{\mathbb{Z}}\frac{^+\!\!A[\U(M)]}{A[\U(M)]} \ \ \text{(Since $\xi$ is an isomorphism)}\\
  &\cong \frac{\mathbb{Z}[M']}{I\mathbb{Z} [M']}\otimes_{\mathbb{Z}}\left(\BZ[\U(M)]\otimes_{\BZ}{^+\!\!A/A}\right)\\
  &\cong \left(\frac{\mathbb{Z}[M']}{I\mathbb{Z} [M']}\otimes_{\mathbb{Z}}\BZ[\U(M)]\right)\otimes_{\BZ}{^+\!\!A/A}\\
  &\cong\frac{\mathbb{Z}[M'\oplus\U(M)]}{I\mathbb{Z} [M'\oplus\U(M)]}\otimes_{\BZ}{\frac{^+\!\!A}{A}} \ (\text{By \cite[Proposition~4.15]{B-G}})\\
  &\cong\frac{\mathbb{Z}[M]}{I\mathbb{Z} [M]}\otimes_{\BZ}{\frac{^+\!\!A}{A}} \ (\text{By \cite[Proposition~4.15]{B-G}})\\
  &\cong \frac{\frac{^+\!\!A}{A}[M]}{I(\frac{^+\!\!A}{A}[M])}  \\
   &\cong \frac{^+\!\!A[M]/A[M]}{I\frac{^+\!\!A[M]}{A[M]}}\\
   &\cong \frac{^+\!\!A[M]/A[M]}{I^+\!\!A[M]/IA[M]} \ \ (\text{By \cite[Remark~4.24 (1)]{RRS}}) \\
   &\cong \frac{^+\!\!A[M]/I^+\!\!A[M]}{A[M]/IA[M]}\  \
   (\text{By \cite[Remark~4.24 (2)]{RRS}}) \\
   &\cong \CI(\frac{A[M]}{IA[M]},\frac{^+\!\!A[M]}{I^+\!\!A[M]})  \ \ \text{(Since $\xi'$ is an isomorphism)}.
 \end{split}
 \]
Hence, we get $\CI\left(\frac{A[M]}{IA[M]},\frac{^+\!\!A[M]}{I^+\!\!A[M]}\right)
\cong\frac{\mathbb{Z}[M']}{I\mathbb{Z}[M']}\otimes_{\mathbb{Z}}\CI(A[\U(M)],^+\!\!A[\U(M)])$.   
\end{proof}

\section{Acknowledgments}
The author thank the referee for the careful reading of the manuscript and for the constructive suggestions that have improved the paper.
 The author acknowledges the financial support (file no. 09/081(1388)/2019-EMR-I) of the Council of Scientific and Industrial Research (C.S.I.R.), Government of India.

\adresa
Md Abu Raihan, Department  of Mathematics, Indian  Institute of Technology Kharagpur, Kharagpur 721302, West Bengal, India,
e-mail: aburaihan908@gmail.com
\end{document}